%% file: main.tex
\documentclass[10pt,letterpaper,leqno]{article}
\usepackage[textwidth=6.28in,textheight=8.65in,centering]{geometry}
\usepackage{mathtools,amssymb,amsthm,booktabs,graphicx,float,xcolor}
\definecolor{linkblue}{RGB}{16,64,107}
\usepackage[colorlinks=true,allcolors=linkblue,bookmarksnumbered=true]{hyperref}
\usepackage[noabbrev,nameinlink]{cleveref}
\input{notation}

\hypersetup{pdftitle={The Value of One More Count in Portfolio Risk Assessment},pdfauthor={Zhengpu Zhao},
 pdfsubject={Sharp Bounds on Expected Shortfall for Two Binary Risks and a Third Exposure with Finitely Many Outcomes}}
\begin{document}
\begin{center}
{\LARGE\bfseries The Value of One More Count\\in Portfolio Risk Assessment\par}
\medskip
{\large Sharp Bounds on Expected Shortfall for Two Binary Risks\\and a Third Exposure with Finitely Many Outcomes\par}
\bigskip
{\large Zhengpu Zhao\par}
\smallskip
\href{mailto:zhengpu@berkeley.edu}{\texttt{zhengpu@berkeley.edu}}
\end{center}
\medskip
\begin{abstract}
We study which count to request when estimating portfolio expected
shortfall (ES) from the three bivariate marginals of two payment
indicators and a baseline exposure with $n$ states. The count gives
the number of records with both payments in one specified state.
For additive losses and real probability tables, we compute sharp
ES bounds for all tail probabilities in linear time after sorting.
At a fixed tail probability, a separate search compares all $n$
states in $O(n^4)$ operations to minimize the largest remaining
ES interval width over feasible replies. For arbitrary cell losses
and compatible reports we construct laws attaining both bounds.
Given only pair counts from equally weighted records, requiring
integer cell counts preserves the minimum ES. We give a sharp
bound on the possible decrease in the maximum.
We test whether a fixed list of linear disclosures determines
compliance with a risk limit for every feasible reply. In a
simulated audit using historical returns, the reply to the minimax
request leaves the limit unresolved. Another count certifies
compliance despite leaving an equally wide interval.
\end{abstract}



\section{Introduction}\label{sec:question}

A firm adds two contracts to an existing portfolio. Each requires
a fixed payment when a specified event occurs. The risk officer
knows the joint distribution of the payment indicators. Two further
reports give the joint distribution of each indicator with the state
of the original portfolio. Each state has a specified baseline loss.

The reports fix the mean and variance of the total loss and the
frequency of simultaneous payments. They need not show how often
both payments coincide with a large baseline loss. The officer
can ask for the number of records with both payments in one
baseline state. Which state should the officer choose?

The reports describe one population exactly. The officer chooses
one state deterministically before learning the answer. States
remain distinct even when their baseline losses coincide. For
equally weighted records the answer is an integer count. For
weighted scenarios it is the corresponding joint probability.

We bound expected shortfall (ES), also called conditional
value-at-risk (CVaR), over all compatible joint laws. At equal
cost per request we measure the value of a count by the reduction
in worst-case absolute error when estimating ES. This amounts to
minimizing the largest remaining ES interval width over feasible
replies. For an inclusive risk limit, a reply certifies compliance
if the largest attainable ES is within the limit and a breach if
the smallest exceeds it.
A request minimizing worst-case error can leave the decision open.

\subsection{Related work}
Doan, Li, and Natarajan \cite{doan} study portfolio optimization with
overlapping marginals. Their running intersection condition fails for
the three pairs here. Whichever pair comes last shares both coordinates
with the union of its predecessors, but neither predecessor contains
both. Dhara, Das, and Natarajan \cite{dhara} treat worst-case ES
with uncertainty around bivariate laws on a general graph. Their
general formulation includes a triangle, which lies outside the
scope of their polynomial reduction for trees. We exploit the two
binary variables and the exact distributions on all three edges.

The reduction of a $2\times2\times n$ table to a transportation
polytope with two rows is classical \cite[Theorem~1.4]{deloera}.
At a fixed threshold the optimization is a fractional knapsack
problem. Plastria and Carrizosa \cite[section~8.1]{plastria}
consider filling a fixed capacity from the nearest weighted sites,
possibly using only part of the last site. In our additive model
the cutoff determines which baseline states are nearest.

Zinchenko and Asimit \cite{za} bound aggregate CVaR under grid
constraints on the joint cumulative distribution
function (CDF). Bounds on grid faces can fix pairwise CDFs.
We examine their proposed search for the lower bound in
\cref{sec:parity}. Rania \cite[Theorems~1 and~3]{rania} gives a
minimax reduction for worst-case ES and, under a Slater
condition, a supergradient with respect to inequality bounds on
dependence. Vayanos, Georghiou, and Yu \cite{vayanos} study
multistage decisions with costly information acquisition.
In our disclosure problem the analyst chooses a cell before
learning its probability. This probability enters the constraints
as an equality, and the objective depends on both endpoints.

\subsection{Contributions}
At a fixed tail probability, we compare all $n$ baseline states
in $O(n^4)$ operations for additive losses and real probability
tables (\cref{prop:disclosure}). For each state we construct a
finite set of candidate replies that includes a maximizer of the
remaining ES interval width. For arbitrary losses, \eqref{eq:verdict}
tests whether two compatible laws can agree on a fixed list of
linear disclosures yet give opposite decisions on a risk limit. This
test extends to integer counts.

To recover the $4n$ cells of the joint table, we need only the
probability of each state occurring together with both payments.
The report on the two indicators fixes the sum of these probabilities.
For arbitrary cell losses, one multiplier of this constraint per
distinct loss certifies the lower bound (\cref{thm:certificate}).
For the upper bound a single strike and multiplier suffice, although
the strike may lie strictly between consecutive losses.

At a single tail probability, direct computation uses at most $4n$
linear programs for the lower bound and one for the upper bound.
For additive losses we optimize expected excess at each strike by
allocating or removing joint payment mass in a window of consecutive
states. Both boundaries move weakly to the right as the strike
increases. Tracking the changes gives both bound curves for real
tables in linear time after sorting (\cref{thm:sweep}). We also
quantify the effect of requiring integer
counts and characterize when pooling states preserves the loss laws
(\cref{thm:integer,prop:pool}).

The counterexamples in \cref{sec:parity} show why a search based
on local slopes can miss the lower endpoint. The applications in
\cref{sec:cash,sec:history} compare the disclosures needed for
estimating ES and for certifying a limit.

\section{Identification on a finite product space}\label{sec:finite}

\subsection{Pairwise marginals and feasible joint laws}
Let $X,Y\in\{0,1\}$ indicate the two events and let
$Z\in\{1,\ldots,n\}$, $n\ge1$, index the outcomes of the third
exposure. We are given the probability tables of $(X,Z)$, $(Y,Z)$
and $(X,Y)$. A \emph{completion} is a joint law $p$ of $(X,Y,Z)$
having these three marginals. Write $\mathcal P$ for the set of
completions. Each cell $(x,y,i)$ has a specified loss $L_{xyi}\in\R$,
with larger values worse. At tail probability $q\in(0,1]$, write
$\ES_q(p)$ for the mean loss in the upper $q$ fraction of the
distribution, using only the required fraction of any mass at the
cutoff. Thus the confidence level is $1-q$.

The identified set is
\[
 \mathcal E_q=\{\ES_q(p):p\in\mathcal P\}.
\]
We assume that the entries of each report are nonnegative and sum
to one, and that the reports agree on every shared marginal.
The unconditional probabilities
\begin{align*}
 m_i&=\Prob(Z=i), & x_i&=\Prob(X=1,Z=i),\\
 C&=\Prob(X=Y=1), & y_i&=\Prob(Y=1,Z=i)
\end{align*}
determine the reports. Within each state $i$ we list cells in the
order $00,10,01,11$, with the first bit referring to $X$. The only
missing entry needed to reconstruct that row is the joint event mass
$t_i=\Prob(X=Y=1,Z=i)$.

\begin{lemma}[Feasibility]\label{lem:feasible}
Every completion has rows
\begin{equation}\label{eq:row}
 p_i(t_i)=(m_i-x_i-y_i+t_i,\ x_i-t_i,\ y_i-t_i,\ t_i),
 \qquad \ell_i\le t_i\le u_i,\qquad \sum_i t_i=C,
\end{equation}
where $\ell_i=\max(0,x_i+y_i-m_i)$ and $u_i=\min(x_i,y_i)$.
Put $c_i=u_i-\ell_i$, $S=\sum_i c_i$, and $B=C-\sum_i\ell_i$.
A completion exists exactly when every $c_i\ge0$ and $0\le B\le S$.
All checks take $O(n)$ operations.
\end{lemma}

\begin{proof}
Given $t_i$, the remaining entries follow from the
margins in that state. Nonnegativity gives the two bounds. The sum
constraint fixes the $11$ cell of the third table and its one-dimensional
marginals fix the other three cells. Starting with $t_i=\ell_i$, add
mass $B$ successively up to the capacities $c_i$. This procedure
terminates precisely under the stated conditions.
\end{proof}

Agreement on the univariate marginals alone need not imply
$0\le B\le S$.

\subsection{Expected excess and tail cutoffs}
Assume henceforth that $\mathcal P$ is nonempty. For
$r_+=\max(r,0)$ write
\begin{equation}\label{eq:ru}
 H_p(k)=\E_p(L-k)_+,\qquad F_p(k)=qk+H_p(k),\qquad
 q\ES_q(p)=\min_{k\in\R}F_p(k).
\end{equation}
Here $H_p(k)$ is the expected excess above the \emph{strike} $k$.
The last equality is the Rockafellar--Uryasev formula
\cite[Theorem~10]{ru}, with $q=1$ included here. The left and right
derivatives of $F_p$ are $q-\Prob_p(L\ge k)$ and $q-\Prob_p(L>k)$.
Thus $k$ minimizes $F_p$ exactly when
\begin{equation}\label{eq:cut}
 \Prob_p(L>k)\le q\le\Prob_p(L\ge k).
\end{equation}
At such a cutoff, $q\ES_q(p)$ equals
$\E_p[L\ind_{\{L>k\}}]+k(q-\Prob_p(L>k))$. Only the required fraction
of a tie enters the average. At least one cutoff belongs to the list
$K$ of $4n$ cell losses, since $F_p$ is affine between successive
losses, with exterior slopes $q-1$ and $q$. This also covers repeated
losses, zero-probability states, and $q=1$.

For a fixed $q$ the direct lower calculation minimizes $F_p(k)$
over the $n$ variables in \eqref{eq:row} at each of at most $4n$
distinct strikes. For the upper endpoint a single linear program
maximizes $e$ in $n+1$ variables subject to \eqref{eq:row} and at
most $4n$ inequalities $qe\le F_p(k)$, $k\in K$.

\subsection{Dual bounds at a fixed strike}
Write $r_i(k)=((L_{xyi}-k)_+)_{xy}$ in cell order and put
\[
 d_i(k)=r_{00i}(k)-r_{10i}(k)-r_{01i}(k)+r_{11i}(k).
\]
The score $d_i(k)$ is the slope of $p_i(t)\cdot r_i(k)$ in $t$.
Transferring probability $\delta$ from $t_i$ to $t_j$ changes
expected excess by $\delta(d_j(k)-d_i(k))$. Introducing a Lagrange
multiplier $\lambda$ for $\sum_i t_i=C$ separates the rows. We call
$\lambda$ the price of joint event mass and write
$\operatorname{ext}_{-}=\min$ and $\operatorname{ext}_{+}=\max$.
For any real $\lambda$ define
\begin{equation}\label{eq:price}
 D_{\pm}(k,\lambda)=qk+\lambda C+
 \sum_i \underset{t\in\{\ell_i,u_i\}}{\operatorname{ext}_{\pm}}
       \bigl(p_i(t)\cdot r_i(k)-\lambda t\bigr).
\end{equation}

\begin{lemma}\label{lem:price}
For every completion $p$ and price $\lambda$,
$D_-(k,\lambda)\le F_p(k)\le D_+(k,\lambda)$. For either inequality,
a choice of $p$ and $\lambda$ makes it an equality.
\end{lemma}

\begin{proof}
Subtract $\lambda t_i$ in each row and add $\lambda C$ to the total.
The adjusted row cost is affine with slope $d_i(k)-\lambda$, so the
two endpoints give its bounds. To minimize, fill $B$ starting from
the lower limits in order of increasing $d_i(k)$. Let $\lambda$ be
the score of the last row receiving mass. Then $t_i=u_i$ if
$d_i(k)<\lambda$ and $t_i=\ell_i$ if $d_i(k)>\lambda$. For
$d_i(k)=\lambda$ the adjusted cost is constant. Hence each row
attains its minimum. For the maximum use decreasing order.
For $B=0$ use the first slope in the corresponding order. If all
capacities vanish, any price works.
\end{proof}

\subsection{Endpoint certificates}
A witness for a value $e$ consists of a completion $p$ and a cutoff
$k$ satisfying \eqref{eq:cut} and $F_p(k)=qe$. The witness proves
attainment, and the price inequalities below certify optimality.

\begin{theorem}[Identification and certificates]\label{thm:certificate}
The set $\mathcal E_q$ is a closed interval
$[e_-(q),e_+(q)]$. Two numbers $l,u$ are its endpoints if and only
if they have witnesses $(p_-,k_-),(p_+,k_+)$ and there are prices
$\lambda_k$ for $k\in K$ and $\lambda_+$ satisfying
\begin{equation}\label{eq:checks}
 D_-(k,\lambda_k)\ge ql\quad(k\in K),\qquad
 D_+(k_+,\lambda_+)\le qu .
\end{equation}
For rational data and rational $q$, rational witnesses and prices
exist, and rational completions attain exactly the rational points of
this interval.
\end{theorem}

\begin{proof}
By \eqref{eq:ru} the ES is the minimum of finitely many affine
functions of $p$, divided by $q$. It is continuous on the compact
convex set $\mathcal P$, so its image is a compact interval.
Given the certificates, \cref{lem:price} bounds every $F_p(k)$ from
below on $K$, and bounds every $F_p(k_+)$ from above. Minimization
in \eqref{eq:ru} proves both bounds, and the witnesses attain them.

Conversely, the lower endpoint satisfies
\begin{equation}\label{eq:lower}
 qe_-(q)=\min_{k\in K}\min_{p\in\mathcal P}F_p(k).
\end{equation}
At every $k\in K$, use \cref{lem:price} to price the inner minimum.
At a minimizing strike its attaining law provides the lower witness.

For the upper endpoint let $G(k)=\max_{p\in\mathcal P}F_p(k)$.
Each ordering of the rows in \cref{lem:price} yields one table,
independent of $k$ once the order is known. Finitely many such tables
suffice for all $k$. For each, $F_p$ is a convex piecewise affine
function and equals the maximum of the lines extending its affine
pieces. Thus $G$ is a maximum of finitely many lines, each lying below
the objective of its own table. Its exterior slopes are $q-1$ and $q$.
Take the rightmost minimizer $k_*$. There are active lines of slopes
$s\le0$ and $t>0$ there, as the left derivative is nonpositive and
the right derivative positive. Mix their tables with weights
$t/(t-s)$ and $-s/(t-s)$. The same mixture of lines is constant.
The mixed law $p_*$ therefore satisfies
\begin{equation}\label{eq:saddle}
 F_p(k_*)\le G(k_*)=F_{p_*}(k_*)\le F_{p_*}(k)
 \qquad(p\in\mathcal P,\ k\in\R).
\end{equation}
This proves $qe_+(q)=\min_k G(k)$ and gives the upper witness.
Pricing the maximum at $k_*$ gives the last inequality in
\eqref{eq:checks}. The rightmost choice works even when $q=1$.

With rational inputs each fill is rational. The upper strike is an
intersection of two lines of distinct rational slopes and rational
intercepts. This gives rational witnesses, endpoints, and prices.
For a rational $e$ between the endpoints, move along the segment
from $p_-$ to $p_+$. Requiring $F_p(k)\ge qe$ for every $k\in K$
cuts out a nonempty closed interval of mixing weights with rational
endpoints. At its first weight some constraint binds, since otherwise
one could move back or the starting value would exceed $e$. This
realizes $e$. Conversely, every rational table has rational ES by
the finite minimum formula.
\end{proof}

For rational inputs the certificate stores $O(n)$ numbers. Checking
the lower inequalities in \eqref{eq:checks} directly costs $O(n^2)$
operations, the single upper inequality $O(n)$. To certify an
inclusive limit $M$ alone, it suffices to find any strike and
price with $D_+(k,\lambda)\le qM$. To prove that every compatible
law breaches the limit, the lower checks must give strict
inequalities $D_-(k,\lambda_k)>qM$ at every grid loss.

\subsection{When a common law minimizes expected excess}
For a fixed law $p$, the function $H_p$ is convex on $\R$ and
affine between consecutive distinct cell losses. The lower envelope
$H_-(k)=\min_{p\in\mathcal P}H_p(k)$ is therefore concave on
each such gap \cite[Proposition~1]{za}. This already suffices to
minimize $qk+H_-(k)$ at grid points, as in
\cite[section~3.4.1]{za}. Convexity on a gap requires a further
condition.

\begin{lemma}\label{lem:gap}
Let the feasible laws on a finite grid form a nonempty compact set.
Between consecutive distinct losses $r<s$, the lower envelope of expected excess is convex
on $[r,s]$ exactly when a common law minimizes it at both endpoints.
\end{lemma}
\begin{proof}
Convexity and concavity together imply affinity. Choose a law
minimizing at the midpoint. Its affine expected excess dominates the affine
minimum throughout the interval and agrees at an interior point, so
the two agree at both endpoints. Conversely, if one law minimizes
at both endpoints, its expected excess is no larger than that of any other law
throughout the gap by affine interpolation.
\end{proof}

\input{sweep}
\input{baseline}
\input{disclosure}
\input{examples}
\input{history}
\input{verification}

\end{document}

%% file: notation.tex
\numberwithin{equation}{section}
\usepackage{aliascnt}
\newtheorem{theorem}{Theorem}[section]
\newaliascnt{lemma}{theorem}
\newtheorem{lemma}[lemma]{Lemma}
\aliascntresetthe{lemma}
\newaliascnt{proposition}{theorem}
\newtheorem{proposition}[proposition]{Proposition}
\aliascntresetthe{proposition}
\newaliascnt{corollary}{theorem}

\aliascntresetthe{corollary}
\theoremstyle{definition}
\newaliascnt{example}{theorem}

\aliascntresetthe{example}
\crefname{example}{Example}{Examples}
\crefname{theorem}{Theorem}{Theorems}
\crefname{lemma}{Lemma}{Lemmas}
\crefname{corollary}{Corollary}{Corollaries}
\crefname{proposition}{Proposition}{Propositions}
\crefname{figure}{Figure}{Figures}
\crefname{table}{Table}{Tables}
\newenvironment{keywords}{\par\smallskip\noindent\small\textbf{Keywords.}\ }{\par}
\newenvironment{MSCcodes}{\par\smallskip\noindent\small\textbf{2020 Mathematics Subject Classification.}\ }{\par}
\ifdefined\pdfinfoomitdate
  \pdftrailerid{}
\fi
\newcommand{\R}{\mathbb{R}}
\newcommand{\E}{\mathbb{E}}
\newcommand{\Prob}{\mathbb{P}}
\newcommand{\ind}{\mathbf{1}}
\newcommand{\dd}{\mathop{}\!\mathrm{d}}
\DeclareMathOperator{\ES}{ES}

%% file: sweep.tex
\section{Computation of sharp bounds on ES}\label{sec:sweep}

For the lower bound, sorting the rows separately at each grid
strike in \cref{lem:price} takes $O(n^2\log(n+1))$ operations.
One ordering suffices to generate both envelopes when
\begin{equation}\label{eq:additive}
 L_{xyi}=z_i+ax+by,\qquad a,b\ge0,\qquad z_1\le\cdots\le z_n.
\end{equation}
Here $z_i$ is the baseline loss and $a,b$ are the two payments.
We retain distinct state labels when several $z_i$ agree, since
pooling their marginals can alter the bounds (\cref{sec:baseline}).
Write $H_+(k)=\max_{p\in\mathcal P}H_p(k)$. By
\eqref{eq:lower} and \eqref{eq:saddle},
\begin{equation}\label{eq:profile}
 qe_\pm(q)=\min_{k\in\R}\{H_\pm(k)+qk\}.
\end{equation}
The envelopes $H_\pm$ are independent of $q$, although the laws
attaining the two bounds may vary with $q$.

\begin{theorem}[Computation for all tail probabilities]\label{thm:sweep}
Under \eqref{eq:additive}, each curve $q\mapsto qe_\pm(q)$ on $(0,1]$
is concave and piecewise affine with $O(n)$ pieces. In $O(n)$
arithmetic operations and comparisons, using $O(n)$ storage, one can
construct a representation from which both bounds can be evaluated
at any $q$ in $O(\log(n+1))$ operations. An additional $O(n)$ operations
suffice to construct attaining laws and the prices in
\eqref{eq:checks}. The bounds count exact operations independent of
bit length. Unsorted states require at most $O(n\log(n+1))$ additional
comparisons.
\end{theorem}

The linear cost of producing a certificate is separate from
the $O(n^2)$ cost of checking it directly by \eqref{eq:checks}.

To prove \cref{thm:sweep}, we first represent an optimal allocation
for each envelope by a window of fixed length. Transfers between
rows then yield the changes in slope of $H_\pm$ and allow us to
recover the extremal laws.

\subsection{Optimal allocation at a fixed strike}
Write $A=a+b$. Expanding the positive parts in $d_i(k)$ gives
\begin{equation}\label{eq:score}
 d_i(k)=\min\bigl\{a,b,\bigl(A/2-|z_i-(k-A/2)|\bigr)_+\bigr\}.
\end{equation}
Indeed, as $k$ increases past $z_i$, the score rises with slope one
until $z_i+\min(a,b)$, stays constant up to $z_i+\max(a,b)$, then
falls with slope $-1$ to zero at $z_i+A$. It vanishes outside this
range. If either payment is zero the score vanishes.

The rows nearest $k-A/2$ have the highest scores. If all four
losses in a row lie on the same side of the strike, the score is
zero. Changing the frequency of joint payments in that row then
leaves its expected excess unchanged, since the positive part in
\eqref{eq:ru} is affine there and the marginals fix its mean loss.

Represent the capacity $c_i$ of row $i$ by the interval
$I_i=[s_{i-1},s_i)$, where $s_0=0$ and $s_i=\sum_{j\le i}c_j$.
For a window $[v,v+h)$ in $[0,S)$ let $w_i(v)$ be its length
inside $I_i$. Consider the allocations
\begin{equation}\label{eq:windows}
\begin{aligned}
 H_+:\quad &h=B,     &t_i&=\ell_i+w_i(v),\\
 H_-:\quad &h=S-B,   &t_i&=u_i-w_i(v).
\end{aligned}
\end{equation}
For $H_+$ the window selects the mass added to the lower bounds.
For $H_-$ it selects the mass removed from the upper bounds. Both
problems therefore require maximizing $\sum_i w_i(v)d_i(k)$.

By \eqref{eq:score}, the scores are unimodal in state order. Hence
the union of the $I_i$ with scores above a threshold is an interval,
as is the union for scores at or above it. Choose the threshold so
that the first interval has length at most $h$ and the second has
length at least $h$. A window of length $h$ can contain the first
and lie within the second. By \cref{lem:price} this gives an optimal
allocation even with ties. For $h=0,S$ the allocation is unique.

\subsection{Ordered transfers between rows}
For $0<h<S$ let $v$ increase from $0$ to $S-h$. The row containing
an endpoint of the window can change only when $v$ or $v+h$ crosses
some $s_i$. Between successive crossings the left endpoint lies in
$I_i$ and the right endpoint in $I_j$, with $j\ge i$. If $i<j$,
increasing $v$ by $d$ within this segment reduces $w_i$ by $d$ and
increases $w_j$ by $d$. If $i=j$ all weights stay fixed. In either
case the derivative of the window score with respect to $v$ is
$d_j(k)-d_i(k)$. For this segment put
\begin{equation}\label{eq:switch}
 b_{ij}=(z_i+z_j+A)/2.
\end{equation}
Comparison of the distances to $k-A/2$ in \eqref{eq:score} gives
$d_j(k)-d_i(k)\le0$ for $k\le b_{ij}$ and the reverse inequality
for $k\ge b_{ij}$. Both indices are nondecreasing in $v$, so the
switch strikes $b_{ij}$ occur in nondecreasing order. At fixed $k$
the window score is therefore first nondecreasing and then
nonincreasing in $v$. Starting at $v=0$, traversing precisely the
segments with $b_{ij}<k$ gives an optimum. Including those with
$b_{ij}=k$ also gives an optimum since their derivative vanishes.
Under either rule the two window endpoints are nondecreasing in $k$.

To list the transfers, initialize $i=j=1$ and $v=0$. While $v<S-h$,
repeat the following steps.
\begin{enumerate}
\item Advance $i$ while $s_i\le v$. Advance $j$ while $s_j\le v+h$.
\item Set $v'=\min(s_i,s_j-h)$. If $i<j$, record a transfer of
      $v'-v$ from $i$ to $j$ at $b_{ij}$.
\item Replace $v$ by $v'$.
\end{enumerate}
The strict loop condition keeps both indices in range even when
some capacities vanish. Each segment has positive length. The interior
breaks are drawn from $s_i$ and $s_i-h$ for $1\le i<n$, so there
are at most $2n-1$ segments. Each index traverses the list once.

\subsection{From transfers to affine pieces}
Recomputing an expected excess from all $n$ rows after each
transfer would take quadratic time. Each transfer changes only
eight cells, so we can update the slopes directly.

Start with the law at $v=0$. A transfer of length $d$ at strike $b'$
changes the cell masses by
$-d(1,-1,-1,1)$ in row $i$ and $d(1,-1,-1,1)$ in row $j$ for the
upper envelope. Reverse both signs for the lower envelope. Denote these
eight signed changes by $\delta_x$, indexed by the corresponding losses
$x$ with repetitions allowed. Then $\sum_x\delta_x=0$ and
$\sum_x\delta_x(x-b')_+=0$, the latter because the scores agree
at the switch. The contribution from activating this transfer is
\begin{equation}\label{eq:jump}
 \ind_{\{k\ge b'\}}\sum_x\delta_x(x-k)_+
       =\sum_x\delta_x\bigl(k-\max(x,b')\bigr)_+ .
\end{equation}
Both sides vanish below $b'$. Above it use
$(x-k)_+=(x-b')_+-(k-b')+(k-\max(x,b'))_+$ and sum.
The contribution to the jump in the right derivative at
$\max(x,b')$ is therefore $\delta_x$.

There are twelve ordered lists of jumps. The initial law contributes
four lists, one per cell type, each ordered by state. Each transfer
contributes to eight more lists, indexed by departing or arriving
row and cell type. For each such list both the underlying loss and
the switch strike are nondecreasing, hence so is their maximum.
Merge the twelve lists, adding jumps at equal strikes. This takes
linear time because their number is fixed. Include the smallest
and largest grid losses even if their masses vanish.

At the smallest loss $k_0$, initialize the ordinate to $\E L-k_0$
and the incoming slope to $-1$. The common mean is
$\sum_i(m_i z_i+ax_i+by_i)$. At each distinct knot, add its jump
to the incoming slope and use the new slope up to the next knot.
Equation \eqref{eq:jump} proves that the resulting ordinates are
exactly $H_\pm$ there. The final ordinate and outgoing slope are zero.

\subsection{Evaluation of the bounds and recovery of extremal laws}
The exterior rays cannot lower the minimum in \eqref{eq:profile},
and on each bounded affine piece a minimum occurs at an endpoint.
It suffices to minimize $y+qk$ on the lower convex hull of the
points $(k,y)=(k,H_\pm(k))$ at the knots, even if $H_-$ fails to
be convex.

Scan points in order of increasing $k$, keeping a stack. Whenever
the last three have a left secant slope at least as large as their
right secant slope, delete the middle one and repeat. This is the
lower chain construction of \cite{andrew}. Each deletion removes a
point on or above the chord, preserving the minimum of $y+qk$ for every $q$.
Each point enters and leaves at most once. On the remaining chain,
the first edge of slope at least $-q$ has a minimizing left endpoint.
If there is no such edge, take the last vertex. Binary search gives
the claimed query time. The minimum of the resulting $O(n)$ affine
functions of $q$ is concave. Each function is minimal on an interval,
so there are at most $O(n)$ pieces.

For the chosen strike $k$ recover two laws, $p^l$ from the transfers
strictly before $k$ and $p^r$ from those up to and including $k$.
For the lower bound, either law realizes the joint minimum in
\eqref{eq:lower} with the strike search extended to $\R$. For the
upper bound the two laws are active immediately to the left and
right, respectively. The one-sided slopes at the minimum imply
\[
 \Prob_{p^l}(L\ge k)\ge q,\qquad \Prob_{p^r}(L>k)\le q.
\]
Return either law satisfying \eqref{eq:cut}. If neither satisfies it,
$\Prob_{p^l}(L>k)>q>\Prob_{p^r}(L\ge k)$. Use the mixture
$\theta p^l+(1-\theta)p^r$ with
\[
 \theta=\frac{q-\Prob_{p^r}(L>k)}
              {\Prob_{p^l}(L>k)-\Prob_{p^r}(L>k)}.
\]
Under this law $\Prob(L>k)=q$ and the expected excess at $k$
remains maximal. Reconstruction takes one linear pass.

Finally, to generate the lower prices, merge the four lists of
grid losses and process the strikes in order. Follow the optimizing
window for the \emph{excluded} mass in \eqref{eq:windows}. For
$0<h<S$, take the first and last rows with $w_i(v)>0$.
The smaller of their scores is the minimum selected score by
unimodality. By optimality every unselected unit has score at most
this value, including the unselected part of a partially filled row.
At this price each adjusted row cost attains its minimum. The endpoints
of the window only move forward, so all prices cost $O(n)$ operations,
including restoring the original order. The same rule for the upper
window gives the single upper price. With $h=0$ use $\min(a,b)$,
and with $h=S$ use zero, both valid by \eqref{eq:score}. This proves
\cref{thm:sweep}.

\subsection{Integral completions for arbitrary cell losses}

Suppose the pair tables give counts from $N$ equally weighted
records, divided by $N$. A completion represents a possible matching
of those records only if all its cell masses are multiples of $1/N$.
We call such a table integral. Only finitely many ES values are
then attainable. The restriction on the law leaves the fractional
cutoff rule \eqref{eq:cut} unchanged, even when $Nq$
is nonintegral.

\begin{theorem}[Indivisible records]\label{thm:integer}
For any cell losses let $e_-^N,e_+^N$ denote the extrema at tail
mass $q$ over integral completions. Put
$D=\max_{s\in K}(\max_i d_i(s)-\min_i d_i(s))$. Then
\[
 e_-^N=e_-(q),\qquad
 0\le e_+(q)-e_+^N\le \frac{D}{2Nq}.
\]
Under \eqref{eq:additive} one can replace $D$ by $\min(a,b)$.
The factor $1/2$ is sharp even for additive losses.
\end{theorem}
\begin{proof}
The greedy fills in \cref{lem:price} are integral since the capacities,
lower bounds and budget are integral in count units. This proves the
lower assertion by \eqref{eq:lower}. At the upper saddle strike $k_*$
let $p^l,p^r$ be the greedy tables of the two active lines in the
proof of \cref{thm:certificate}. Each line supports its table's
objective from below. Its slope lies between the one-sided derivatives,
so $\Prob_{p^l}(L\ge k_*)\ge q$ and $\Prob_{p^r}(L>k_*)\le q$.

Pass from $p^l$ to $p^r$ by moving one count of $11$ mass at a time
from a row above its target to a row below it, adjusting the other
cells by \eqref{eq:row}. Each transfer is feasible, and the reverse
transfer is feasible from $p^r$. The two rows must have equal scores
at $k_*$, since otherwise one move would improve a maximizing table.
Inductively every table on this path maximizes $F_p(k_*)$.

If any table on the path satisfies \eqref{eq:cut}, the upper gap is
zero. Otherwise take the first with $\Prob(L\ge k_*)<q$. Its
predecessor has $\Prob(L>k_*)>q$. A mixture of these neighbors
with $\Prob(L>k_*)=q$ therefore attains $e_+(q)$. Round to the
neighbor of larger weight, choosing either at equality. At any strike
$s$ the two neighbors' objectives differ by $|d_i(s)-d_j(s)|/N$
for the rows $i,j$ of the transfer. The rounded objective differs
from the mixture's by at most $D/(2N)$ uniformly on $K$, hence
also on $\R$ by affine interpolation and the constant score
differences on the exterior rays. Taking minima and dividing by
$q$ proves the bound. Equation \eqref{eq:score}
gives the additive version. Equality is attained in
\cref{sec:parity}.
\end{proof}

For a limit $M$, the real-valued calculation already establishes
that some integral completion breaches the limit whenever
$e_+(q)>M+D/(2Nq)$. When $M<e_+(q)\le M+D/(2Nq)$, a decision
based on the upper bound alone may require a separate check of
the available counts.

%% file: baseline.tex
\subsection{Pooling states with equal baseline losses}\label{sec:baseline}

We return to real-valued tables and the additive loss
\eqref{eq:additive}. Two states may have
the same baseline loss either initially or after rounding. Summing
their marginals can enlarge the feasible range of joint payment
probabilities. We construct at most two rows per distinct rounded
baseline loss that preserve the set of attainable loss laws.

Let $\widehat z_i$ denote the rounded value of $z_i$ and group
states with the same representative into a bin $J$. For each bin
define
\[
 (A_0,A_1,A_2,A_3)=\sum_{i\in J}
 (m_i-x_i-y_i+\ell_i,\ x_i-u_i,\ y_i-u_i,\ \ell_i),
 \qquad \gamma_J=\sum_{i\in J}c_i .
\]
The first four entries sum the individual cell minima before
enforcing $C$. The fifth is the remaining capacity.

\begingroup
\interlinepenalty=10000\relax
\predisplaypenalty=10000\relax
\begin{theorem}\label{thm:round}
Use the following two rows per bin at its representative, dropping
zero-mass rows and keeping the original $(X,Y)$ table.
\begin{equation}\label{eq:bin}
\begin{array}{c|ccc}
 &m&x&y\\ \hline
 1&A_0+A_1+2\gamma_J&A_1+\gamma_J&\gamma_J\\
 2&A_2+A_3&A_3&A_2+A_3
\end{array}
\end{equation}
This preserves all attainable rounded loss laws. For either endpoint
$e$ and its rounded counterpart $\widehat e$, put
$\Delta=z_Z-\widehat z_Z$. Then
\begin{equation}\label{eq:error}
 -\ES_q(-\Delta)\le e-\widehat e\le\ES_q(\Delta),\qquad
 |e-\widehat e|\le \min\{\|\Delta\|_\infty,\ \E|\Delta|/q\}.
\end{equation}
\end{theorem}
\endgroup
\begin{proof}
By \eqref{eq:row} the first row has cells
$(A_0+t,A_1+\gamma_J-t,\gamma_J-t,t)$ for $0\le t\le\gamma_J$
and the second is $(0,0,A_2,A_3)$. Their sum equals the sum of the
original rows for $t=\sum_{i\in J}(t_i-\ell_i)$. Conversely, every
$t\in[0,\gamma_J]$ can be distributed among the original rows
up to their capacities $c_i$. In both problems the total mass of
the $11$ cells is $C$, proving the first assertion.

Adding strikes in $(U+V-s-t)_+\le(U-s)_++(V-t)_+$ and taking
infima gives subadditivity of ES. Apply it in both directions to
the original and rounded losses under each completion. The law of
$\Delta$ is fixed, so both extrema obey the signed bounds.
Monotonicity bounds both $\ES_q(\pm\Delta)$ by
$\|\Delta\|_\infty$. Evaluating \eqref{eq:ru} at zero also bounds
each by $\E|\Delta|/q$.
\end{proof}

For each bin write $[l_J,u_J]=[A_3,A_3+\gamma_J]$ for its local
range of $11$ mass. Summing the two rows into one instead gives
$L_J=l_J-\min(A_0,A_3)$ and $U_J=u_J+\min(A_1,A_2)$ by \eqref{eq:row}.

\begin{proposition}\label{prop:pool}
For $a,b>0$, one row per bin preserves all rounded loss laws exactly
when each bin satisfies
\begin{equation}\label{eq:pool}
 \Big[\max\big\{L_J,C-\sum_{I\ne J}U_I\big\},
       \min\big\{U_J,C-\sum_{I\ne J}L_I\big\}\Big]\subseteq[l_J,u_J].
\end{equation}
If either increment is zero, pooling always preserves the loss law.
\end{proposition}
\begin{proof}
The left interval is the pooled range after enforcing $C$, by
\cref{lem:feasible}. Testing all inclusions takes linear time using
the sums of the bounds. The inclusions hold precisely when the
sets of feasible mass vectors agree. For positive increments,
distinct vectors induce distinct laws. At the smallest representative
where the vectors differ, the $00$ mass changes by the same amount as
the $11$ mass. All other changes occur strictly higher. For a zero
increment one observed pair determines the loss law.
\end{proof}

%% file: disclosure.tex
\section{Optimal disclosure and risk limits}\label{sec:disclosure}

Fix $q$ and suppose the reports leave ES undetermined. We choose
one row $j$ deterministically before learning the reply $r=t_j$.
We retain the original rows because a request can distinguish states
with equal baseline losses. By \eqref{eq:row}, any cell in row $j$
determines $t_j$. Let $e_\pm^j(r)$ be the sharp ES bounds given $r$.
At equal cost per row we compare requests by the largest remaining
width
\[
 W_j=\max_{r\in J_j}\{e_+^j(r)-e_-^j(r)\},\qquad
 J_j=[\ell_j,u_j]\cap
 \Big[C-\sum_{i\ne j}u_i,\ C-\sum_{i\ne j}\ell_i\Big].
\]
Here $J_j$ is the range of $t_j$ for real probability tables. By
\cref{lem:feasible} the other rows can accommodate $C-r$ exactly
when it lies between the sums of their lower and upper bounds.
We assign no prior distribution to the disclosed probability.

For each reply the midpoint estimate has worst absolute error
equal to half the interval width. Both endpoints are attainable,
so no estimate can reduce this error. Maximizing over replies gives
the radius of information $W_j/2$ for row $j$ \cite[Appendix~A.3]{novak}.
An optimal request for estimation minimizes $W_j$.

For an inclusive risk limit $M$, the disclosed value $r$ certifies
compliance if $e_+^j(r)\le M$ and a breach if $e_-^j(r)>M$.
The request guarantees a decision if and only if no $r\in J_j$
satisfies $e_-^j(r)\le M<e_+^j(r)$. A row minimizing $W_j$ need
not satisfy this condition.

\subsection{Testing a fixed list of disclosures}
A list of $m$ linear disclosures is a map $p\mapsto Ap\in\R^m$
specified before any answers are known. Let $W(A)$ denote the
largest difference in ES between completions giving the same
answers. For $Ap=t_j(p)$ this equals $W_j$.

\begin{proposition}\label{prop:fixedlist}
For arbitrary cell losses,
\[
 qW(A)=\max_{k\in K}\ \max_{p,p'\in\mathcal P,\,z\in\R}
 \{z-F_{p'}(k):Ap=Ap',\ z\le F_p(h)\ (h\in K)\}.
\]
Some feasible answer leaves the verdict on an inclusive limit $M$
open if and only if for some $k\in K$ the program
\begin{equation}\label{eq:verdict}
 \max_{p,p'\in\mathcal P,\,z\in\R}
 \{z:Ap=Ap',\ F_{p'}(k)\le qM,\ z\le F_p(h)\ (h\in K)\}
\end{equation}
is feasible with optimum strictly above $qM$.
\end{proposition}
\begin{proof}
For any pair with $Ap=Ap'$, the largest feasible $z$ in the
first problem is $q\ES_q(p)$ by \eqref{eq:ru}. Maximizing also
over $k$ subtracts $q\ES_q(p')$, proving the formula. The maximum
exists by compactness of the set of such pairs and continuity of ES.

In \eqref{eq:verdict}, $F_{p'}(k)\le qM$ certifies that $p'$
satisfies the limit, while $z>qM$ forces $p$ to breach it.
Conversely any such pair gives a feasible point with $z>qM$ by
choosing a cutoff for $p'$ in $K$ and setting $z=q\ES_q(p)$.
\end{proof}

Each test uses at most $4n$ linear programs with $2n+1$ variables
after \eqref{eq:row}. For $N$ equally weighted records, require
integer entries in $Np$ and $Np'$ to exclude fractional matches.
The same proof gives mixed-integer linear programs.

\subsection{Optimal disclosure for additive losses}
For real probability tables under \eqref{eq:additive}, we partition
$J_j$ into intervals on which the lower bound is concave and
the upper bound affine. The width is convex on each interval,
so we need only check the endpoints.

\begingroup
\postdisplaypenalty=10000\relax
\begin{proposition}\label{prop:disclosure}
Under \eqref{eq:additive}, $O(n^2)$ applications of the sweep
in \cref{thm:sweep} suffice to compute $W_j$ for one row, at a total
cost of $O(n^3)$ operations. Comparing all $n$ rows takes
$O(n^4)$ operations. The maximum width is attained among the
following candidate answers. Include the endpoints of $J_j$ and
every corner of $e_+^j$. For each $k\in K$, order the rows other than $j$ by increasing
$d_i(k)$. For each prefix $P$ of this order also include
\[
 C-\sum_{i\ne j}\ell_i-\sum_{i\in P}c_i
 \quad\text{if it belongs to }J_j .
\]
For rational inputs the search and both attaining laws can use
rational arithmetic throughout.
\end{proposition}
\endgroup

\begin{proof}
For fixed $k$, minimizing $F_p(k)$ with $t_j=r$ fills the other rows
in the specified order. The amount left to fill is
$C-r-\sum_{i\ne j}\ell_i$. Thus the minimum is affine between
successive prefix values and endpoints. On each common subinterval
$e_-^j$ is concave by \eqref{eq:lower}, as a minimum of affine
functions. Wherever $e_+^j$ is also affine, the width is convex and
attains its maximum at an endpoint.

If $J_j$ is a singleton, only one evaluation is needed. Otherwise
we locate the breakpoints of $e_+^j$ using the prices in
\eqref{eq:price}. To impose $t_j=r$, split row $j$ according to $X$
into two rows at $z_j$ with $(m,x,y)$ equal to $(m_j-x_j,0,y_j-r)$
and $(x_j,x_j,r)$. Both rows have zero capacity. Merging them
gives exactly the completions satisfying the disclosure.

At a trial value $s\in J_j$, \cref{thm:sweep} gives an upper saddle
strike $k$ and a price $\lambda$ on the remaining rows. Keeping this
strike and price fixed while varying $r$ in \eqref{eq:price} gives
\[
 q e_+^j(r)\le q e_+^j(s)+(d_j(k)-\lambda)(r-s).
\]
The remaining budget contributes $\lambda(s-r)$ to the change,
the disclosed row $d_j(k)(r-s)$. This bound holds even at the
ends of $J_j$. Thus each evaluation supplies a supporting line
for $q e_+^j$ on the whole interval.

These lines can be chosen with only $O(n^2)$ distinct slopes.
For $k\in K$, choose $\lambda$ from the $n$ scores at $k$.
For an empty or full residual budget the largest or smallest
remaining score works, respectively.
For $k\notin K$, the sweep records only positive transfers
between distinct rows. Thus a returned $k$ must be the strike
$b_{im}$ of a transfer from row $i$ to row $m$. Immediately
before the transfer, $t_i>\ell_i$ and $t_m<u_m$. Hence any optimal
price satisfies $d_m(b_{im})\le\lambda\le d_i(b_{im})$.
At the switch the two scores coincide, fixing $\lambda$. Each
ordered pair contributes at most one slope, even if several pairs
share a switch strike. Parallel supporting lines must coincide,
since the higher one could never touch the curve. Hence the upper
curve is the minimum of $O(n^2)$ lines.

Sort the prefix values together with the endpoints of $J_j$.
Compute one supporting line at each of these values and reuse it
on both adjacent intervals. If either line touches the curve at
both ends of an interval, concavity implies that the curve is
affine there. Otherwise the two lines intersect in the interior.
Evaluate the curve at this crossing. If it meets the lines there,
concavity determines both affine pieces. Otherwise the curve lies
strictly below the intersection and a supporting line there has
slope strictly between the endpoint slopes. In that case subdivide
the interval at the intersection and repeat on each side.

By concavity the slopes are nonincreasing from left to right.
The slope ranges of distinct active intervals therefore have
disjoint interiors, so each subdivision uses a new slope. Starting
with $O(n^2)$ intervals, at most $O(n^2)$ subdivisions and terminal
checks suffice. Sorting costs $O(n^2\log(n+1))$ per row. Each
sweep takes $O(n)$ operations since splitting a row preserves
baseline order. Repeating for every row gives the stated total.
All intersections and witnesses are rational for rational inputs.
\end{proof}

%% file: examples.tex
\section{Counterexamples}\label{sec:parity}

\subsection{The optimizing law and the optimizing strike}
Maximizing ES over the vertices of $\mathcal P$ can understate
the upper endpoint. For $G(k)=\max_{p\in\mathcal P}F_p(k)$,
minimizing $G(k)/q$ over the loss grid can overstate it.

Let $X,Y,Z$ be bits, each fair, with every pair independent.
For $0\le u\le1/4$, assign mass $u$ to \emph{each} even-parity
cell and $1/4-u$ to each odd-parity cell. Write $p(u)$ for this law.
Each two-coordinate cell sums to $1/4$. Conversely, fixing the mass
$u$ at $000$ fixes its three neighbors by subtraction from $1/4$,
then the three cells with two ones, then $111$. This is the entire
set of completions. The aggregate loss $X+Y+Z$ takes values
$0,1,2,3$ with probabilities $u,3(1/4-u),3u,1/4-u$.

At $q=1/2$, evaluating \eqref{eq:ru} at the four losses yields
\[
 \ES_{1/2}(p(u))=\min\{3,\ 2+2u,\ 5/2-2u,\ 3\}.
\]
Both endpoints of the probability segment give the smallest ES, 2.
Only $u=1/8$ gives the largest, $9/4$. The unique upper saddle
strike is $3/2$. Indeed, on $1\le k\le2$,
\begin{equation}\label{eq:parity}
 H_{p(u)}(k)=3u(2-k)+(1/4-u)(3-k)
            =(3-k)/4+u(3-2k).
\end{equation}
At $k=3/2$ every law gives the same expected excess, and $p(1/8)$
puts mass $1/2$ strictly above it. The slopes of $G/q$ immediately
to the left and right are $-1/2$ and $1/2$. On the grid its minimum
is $5/2$ (\cref{fig:geometry}).

\input{geometry}

With $N=4$ the only integral choices are $u=0$ and $1/4$.
The upper endpoint drops by $1/4=1/(2Nq)$, attaining the bound
in \cref{thm:integer} since $D=a=b=1$. With $N=8$ the same pair
probabilities permit $u=1/8$. Every matching of the four records
satisfies an ES limit of $2.1$. With eight records, some matchings
breach the limit and others satisfy it.

The bounds in \cref{thm:sweep} hold separately at each confidence
level. A single law need not attain the whole upper curve. Here
$\ES_{1/4}(p(u))=3-4u$, whose maximum requires $u=0$, whereas the
maximum at $q=1/2$ requires $u=1/8$. The lower curve also need not
come from a single law. Its minimum at $q=1/4$ requires $u=1/4$,
whereas $\ES_{3/4}(p(u))=5/3+4u/3$ has its minimum only at $u=0$.
All these identities follow from the same four strikes.

\subsection{The lower partial value in a CDF-constrained problem}

For a fixed law the expected excess is convex in the strike. In the
right panel of \cref{fig:geometry} no law minimizes it at both
ends of the gap. By \cref{lem:gap} the lower envelope cannot be
convex there.
Zinchenko and Asimit \cite[section~3.3, Theorem~2]{za} assert convexity
of the optimized lower partial value function and linearity between
consecutive sorted aggregate losses. Their constraints concern bounds
on the joint CDF. We give CDF bounds whose feasible laws are
exactly $p(u)$ for $u$ in a prescribed interval. Parity tables
also appear in \cite[section~6.2, Tables~5--7]{za}.

\begin{proposition}\label{prop:failure}
There are ordered joint CDF bounds satisfying \cite[(1), (3)--(6)]{za}
for three risks with two equally likely outcomes each, for which
the lower partial value is neither convex nor affine on a single gap
between successive aggregate losses. Both failures persist with
strictly positive cell probabilities and distinct aggregate losses.
\end{proposition}

\begin{proof}
In the notation of \cite{za}, take $n=3$, $m=2$, and outcomes
$x_{j,1}=0$, $x_{j,2}=1$. Write $F_u$ for the joint CDF of $p(u)$.
On the grid, the CDF at a point having $0,1,2,3$ one-bits respectively
is $u,1/4,1/2,1$. For $0\le l<h\le1/4$ take the lower CDF to be
$F_l$ and the upper to be $F_h$. They are ordered everywhere, since a
negative threshold in any coordinate gives zero and other thresholds
reduce to grid points by rounding down and capping at one.

On the grid only the $000$ entry can vary. The bounds force
$p_{000}=u\in[l,h]$. Subtracting this from each one-bit CDF gives
$1/4-u$ for each one-bit cell. Each two-bit CDF now gives
$1/2-u-2(1/4-u)=u$ for the corresponding probability, and normalization
gives $p_{111}=1/4-u$. Conversely every $p(u)$ in this range is
feasible, with the two slacks of \cite[(6)]{za} at $000$ equal to
$u-l$ and $h-u$ and all other slacks zero.

Use $t$ for the strike as in \cite{za}. The gap $[1,2]$ is the interval
between the fourth and fifth sorted losses. By \eqref{eq:parity},
$\underline v(t)=\min_{l\le u\le h}H_{p(u)}(t)$ uses $l$ below
$3/2$ and $h$ above it. Thus
\[
 \underline v(1)=1/2+l,\qquad \underline v(3/2)=3/8,\qquad
 \underline v(2)=1/4-h .
\]
The midpoint exceeds the endpoint average by $(h-l)/2$. Using the
interior points $5/4,3/2,7/4$ gives a gap $(h-l)/4$. Both contradict
convexity. For the rescaled objective
$\underline{\mathrm{val}}(t)=t+\underline v(t)/q$ the gaps are divided
by $q$, so the epigraph also fails to be convex.

For distinct sums, keep the same indices and take positive outcomes
$4,5,6$. The losses are $0,4,5,6,9,10,11,15$ and the CDF argument
is unchanged. On $[6,9]$ the hinge is
$(15-t)/4+u(15-2t)$. Its minimum has a strict downward jump in slope
at $15/2$. Taking $0<l<h<1/4$ keeps every cell strictly positive.
\end{proof}

Consider the interpolation in the proof following Figure~2 of
\cite{za}. Take $t(s)=3/2+s/2$, so that $s=\pm1/2$ gives the
interior strikes $5/4$ and $7/4$. Write
$h_-(s)=H_{p(l)}(t(s))$ and $h_+(s)=H_{p(h)}(t(s))$.
Along $s=1/2-\tau$ both the law and the strike vary. Thus
\[
 \frac{\dd}{\dd\tau}
 \bigl[\tau h_-(s)+(1-\tau)h_+(s)\bigr]
 =h_-(s)-h_+(s)-\tau h_-'(s)-(1-\tau)h_+'(s).
\]
Differentiation at a fixed law omits the first difference.
The minus signs arise because the strike decreases.
For $l=0,h=1/4$ the interpolated value is
$3/16+\tau/2-\tau^2/4$. At $\tau=1/2$ every mixture of the
two laws gives $3/8$, precluding the strict improvement required
for the contradiction.

\subsection{A lower bound missed by the line-intersection rule}
The lower optimizer in \eqref{eq:parity} changes at $3/2$.
A local slope of the lower curve need not support it globally.
To test the line-intersection recursion in
\cite[section~3.4.2]{za}, take unit increments, $l=1/8$, $h=3/16$,
$q=1-\alpha=3/5$. Every cell has probability at least $1/16$.
On $[0,1]$ and $[2,3]$ the lower hinges are $3/2-(1-l)t$ and
$(1/4-h)(3-t)$, respectively. With \eqref{eq:parity}, this gives
successive slopes $-11/24,1/6,-1/24,43/48$ for
$\underline{\mathrm{val}}$ on the intervals cut by $0,1,3/2,2,3$.
Its local minima at 1 and 2 have values $49/24$ and $101/48$.

Start at 0 and 3 with the inward derivatives, selecting $p(l)$
at zero and $p(h)$ at three among the tied optimizers.
The lines $5/2-(11/24)t$ and $3+(43/48)(t-3)$ meet at
$\tilde t=21/13$. The objective there is $441/208$, below both
initial values, so the equality stopping rule does not apply.
The optimizer is uniquely $p(h)$ and the slope from \cite[(7)]{za}
is $-1/24$. The update for a nonpositive slope replaces the left
endpoint by $\tilde t$, discarding the unique global minimum at 1.
The minimum on the remaining interval is $101/48$, larger by $1/16$.
This failure concerns the line-intersection update with inward
slopes. The authors also mention a midpoint step. Concavity on
each grid gap still justifies the exhaustive search in
\cite[section~3.4.1]{za} and \eqref{eq:lower}.

\subsection{Pooling states without rounding}
Pooling can fail the test in \cref{prop:pool} and widen the ES
interval even when $\Delta=0$.
Let two states of mass $1/4$ each have baseline zero, one always
$11$ and the other always $00$. A third state of mass $1/2$
has baseline one with $x_i=y_i=1/4$.
Set $C=1/4$, $a=b=1$, and $q=1/4$. The first state uses all the
$11$ mass, and the ES equals 2. Pooling the first two states before
computing capacity permits moving all the $11$ mass to the third
state, giving ES 3. The pooled reports no longer certify a
limit of 2.5. Retaining the five totals per bin
and the $(X,Y)$ table preserves the forced mass through
\eqref{eq:bin} and recovers the original ES of 2.

\section{Applications}
In both portfolios the pairwise reports leave compliance unresolved.

\begin{table}[!b]
\caption{The first four columns give the baseline and the two
event tables. All probability columns, including $t_i$ at both
extrema, are in percent of total mass. The last column gives lower
prices in cash units at the four strikes in cell order.}
\label{tab:stress}
\centering
\begin{tabular}{r rrr rr c}
\toprule
$z_i$ & $100m_i$ & $100x_i$ & $100y_i$ & $100t_i^-$ & $100t_i^+$ &
$(\lambda_k)_{k\in K_i}$\\
\midrule
$-4$ &30&2&4&2&0   &$(0,0,0,4)$\\
$0$  &40&5&6&2&0   &$(0,0,2,0)$\\
$3$  &20&4&5&0&0.5 &$(0,2,5,0)$\\
$9$  & 8&4&3&0&3   &$(0,2,0,0)$\\
$15$ & 2&1&1&0&0.5 &$(4,0,0,0)$\\
\bottomrule
\end{tabular}
\end{table}

\subsection{A synthetic portfolio}\label{sec:cash}
A bank can request one cell probability in addition to the three
pairwise reports. Its choice depends on the confidence level.
The one-period loss comprises a baseline loss with five possible
values plus payments of 8 and
11 cash units on events $X$ and $Y$, respectively. Negative
losses are gains. The first four columns of \cref{tab:stress}
give the baseline and its two pair reports.

In the order of \eqref{eq:row}, the $(X,Y)$ table is
$(0.69,0.12,0.15,0.04)$.
All probabilities are exact. The bank sets an inclusive limit of
25 cash units on 95\% ES.

At $q=0.05$, \cref{thm:sweep} gives a minimum ES of 21.8 and a
maximum of 27.3 at strikes 19 and 18.5, respectively.
The columns $100t_i^-$ and $100t_i^+$ show the corresponding joint
event allocations.

Here $K_i=(z_i,z_i+8,z_i+11,z_i+19)$. The lower law puts
$3\%,1\%,1\%$ at $20,23,26$. Substitution in \eqref{eq:price}
gives $\min_{k\in K}D_-(k,\lambda_k)=1.09$. At 18.5 the scores
are $(0,0.5,3.5,8,3.5)$. Price 3.5 fills the fourth state and
allows the equal split in the table, putting exactly $5\%$ above
the strike with $D_+(18.5,3.5)=1.365$. By \cref{thm:certificate},
dividing the two price bounds by $0.05$ gives the ES endpoints.

The endpoint laws differ in $t_4$. Other laws can agree on $t_4$
and disagree on ES. At equal cost per request, the bank uses
\cref{prop:disclosure} to choose the row with the smallest
worst-case width $W_j$ before learning the reply.

\begin{table}[htbp]
\caption{ES interval widths in cash units for the portfolio in
\cref{tab:stress}. The last five columns give the worst remaining
width $W_j$. Parentheses give one reply attaining it, in percent
of total mass ($100t_j$). Bold marks the minimum in each row.}
\label{tab:disclosure}
\centering
\begin{tabular}{@{}r r r r r r r@{}}
\toprule
Tail mass & Before & \multicolumn{5}{c}{Baseline loss $z_j$ for the requested row}\\
\cmidrule(l){3-7}
$q$ & disclosure & $-4$ & $0$ & $3$ & $9$ & $15$\\
\midrule
$0.05$  & $5.5$ & $5.5\,(0)$ & $4.7\,(0)$ & $5.3\,(0.5)$
        & $\mathbf{2.2}\,(0)$ & $5.1\,(0.5)$\\
$0.025$ & $6.8$ & $6.8\,(0)$ & $6.4\,(0)$ & $6.8\,(0)$
        & $\mathbf{3.2}\,(0)$ & $4.8\,(1)$\\
$0.01$  & $8$ & $8\,(0)$ & $8\,(0)$ & $8\,(0)$
        & $8\,(0)$ & $\mathbf{2}\,(0)$\\
\bottomrule
\end{tabular}
\end{table}

At 95\% and 97.5\%, the joint event probability $t_4$ at a
baseline loss of 9 minimizes $W_j$ (\cref{tab:disclosure}).
At 95\% it reduces the worst absolute error of the midpoint
estimate from 2.75 to 1.10 cash units. At 99\% only $t_5$, at
a baseline loss of 15, guarantees a reduction.

For the limit on 95\% ES, fix $q=0.05$ and $t_4=r\in[0,0.03]$. Then
\[
 e_-^4(r)=21.8+160r,\qquad
 e_+^4(r)=\min(24+120r,24.6+90r).
\]
Indeed, rows four and five put at least $0.09-r-t_5\ge0.05$
at or above 17. Thus a cutoff exists with $k\ge17$, where
$0=d_1\le d_2=(19-k)_+\le\min(d_3,d_5)$.
The lower law fills $0.04-r$ in the first two rows, starting
with row one. Its upper $5\%$ has masses $0.03-r,0.01,0.01,r$
at $20,23,26,28$. For the upper law take $t_1=t_2=0$.
Up to $r=0.02$ use $(t_3,t_5)=(0.03-r,0.01)$ with strike 20
and residual price 2. Thereafter take $t_3=t_5=(0.04-r)/2$
with strike 18.5 and price 3.5. Both choices satisfy \eqref{eq:cut}
and attain the upper price bound.

A report $r\le1/120$ therefore certifies the limit of 25, while
$r>0.02$ establishes a breach. Both verdicts are possible for
$1/120<r\le0.02$, even after the request minimizing $W_j$.

At $q=0.01$ fix $t_5=r$. The tail contains $r$ at 34 and
$0.01-r$ between 26 and 28, with either extreme attainable by
setting $t_4=0$ or $t_4=0.01-r$. Thus the width is $2-200r$.
Setting any other single $t_j$ to zero still permits both 26
and 34 as tail means.

%% file: geometry.tex
\begin{figure}[!hb]
\centering
\setlength{\unitlength}{1pt}
\begin{picture}(318,101)
\footnotesize
\put(89,94){\makebox(0,0){ES at a fixed law}}
\put(247,94){\makebox(0,0){Bounds at a fixed strike}}
\linethickness{1.1pt}
\multiput(29,21)(158,0){2}{\line(0,1){63}}
\multiput(29,21)(158,0){2}{\line(1,0){120}}
\multiput(29,51)(158,0){2}{\line(1,0){3}}
\multiput(29,81)(158,0){2}{\line(1,0){3}}
\multiput(29,21)(60,0){3}{\line(0,-1){2.5}}
\multiput(187,21)(60,0){3}{\line(0,-1){2.5}}
\multiput(25,21)(158,0){2}{\makebox(0,0)[r]{$2$}}
\multiput(25,51)(158,0){2}{\makebox(0,0)[r]{$2.25$}}
\multiput(25,81)(158,0){2}{\makebox(0,0)[r]{$2.5$}}
\put(29,11){\makebox(0,0){$0$}}
\put(89,11){\makebox(0,0){$1/8$}}
\put(149,11){\makebox(0,0){$1/4$}}
\put(89,0){\makebox(0,0){Parity mass $u$}}
\put(187,11){\makebox(0,0){$1$}}
\put(247,11){\makebox(0,0){$3/2$}}
\put(307,11){\makebox(0,0){$2$}}
\put(247,0){\makebox(0,0){Strike $k$}}
\put(247,75){\makebox(0,0){Upper}}
\put(247,30){\makebox(0,0){Lower}}
\linethickness{1.35pt}
\put(29,21){\rotatebox[origin=l]{26.56505}{\line(1,0){67.08204}}}
\put(89,51){\rotatebox[origin=l]{-26.56505}{\line(1,0){67.08204}}}
\put(187,81){\rotatebox[origin=l]{-26.56505}{\line(1,0){67.08204}}}
\put(247,51){\rotatebox[origin=l]{26.56505}{\line(1,0){67.08204}}}
\multiput(187,21)(7,3.5){9}{\rotatebox[origin=l]{26.56505}{\line(1,0){4.47214}}}
\multiput(247,51)(7,-3.5){9}{\rotatebox[origin=l]{-26.56505}{\line(1,0){4.47214}}}
\multiput(89,51)(158,0){2}{\circle*{4}}
\end{picture}
\caption{Expected shortfall at $q=1/2$. Left, ES peaks at $2.25$
when $u=1/8$ and equals $2$ at both endpoints. Right, the upper
(solid) and lower (dashed) envelopes of $F_p(k)/q$ meet at $k=3/2$.
Checking only the loss levels $1$ and $2$ gives an upper bound of $2.5$.}
\label{fig:geometry}
\end{figure}
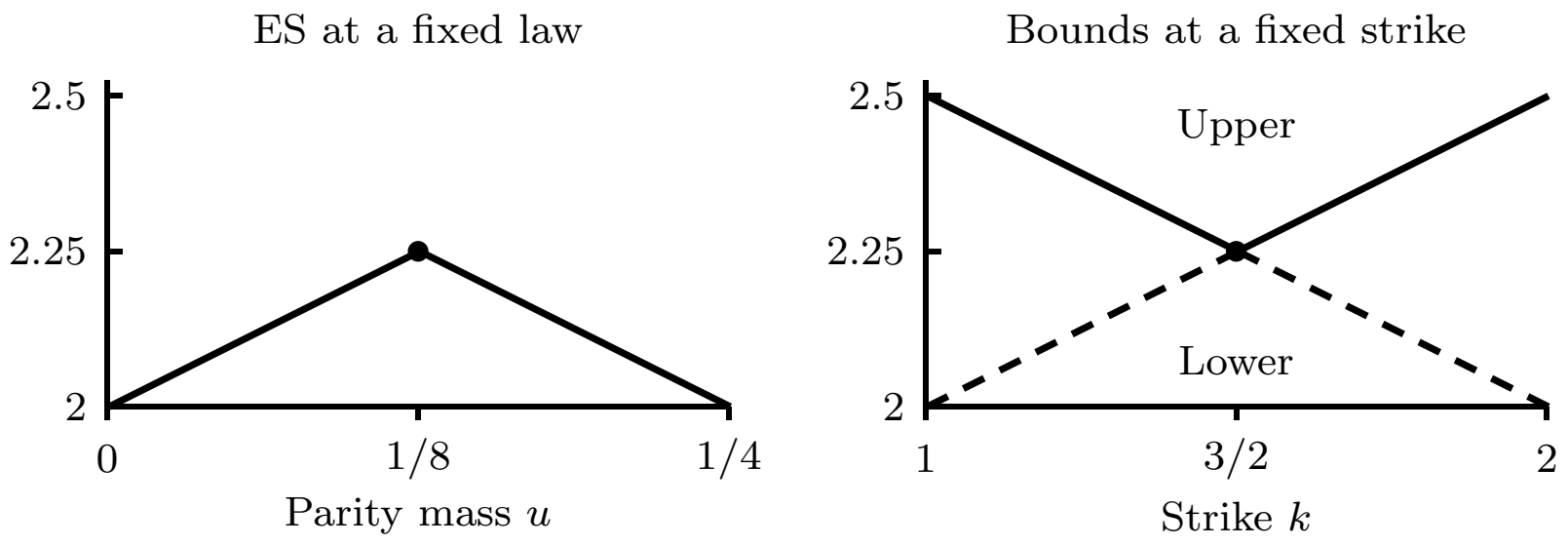

%% file: history.tex
\subsection{A historical audit of a monthly loss limit}\label{sec:history}

We mask the dates in three pairwise reports on a hypothetical
portfolio. Each covers the same 720 months. The risk officer
can request counts from the records custodian. We restore the
dates to check the results.

We use the October 2026 vintage of French's ten US industry portfolios
\cite{french}. Let $M,T,E$ denote the value-weighted monthly percentage
returns on manufacturing, high technology and energy from January 1965
through December 2024, with dividends reinvested on ex-dates.
The gross loss in dollars per \$100 of notional is
\[
 L=z+5X+5Y,\qquad z=\operatorname{round}_{2.5}(-M),\quad
 X=\ind_{\{T\le-5\}},\quad Y=\ind_{\{E\le-5\}} .
\]
We use the published returns in percentage points to two decimal
places. We round the manufacturing loss to the nearest \$2.50,
with half steps away from zero. The portfolio writes one digital
contract on technology and one on energy. Each pays \$5 when its sector falls
by at least $5\%$. We exclude premiums, funding and trading costs.
The reports give frequencies for $(X,Y)$, $(X,z)$ and $(Y,z)$.
For each requested $z$ the custodian supplies the count of months
with both triggers in that row.

Each month has weight $1/720$. The inclusive \$20 limit on gross
95\% ES permits at most \$720 in total losses over the worst 36
months. We chose this threshold to illustrate an unresolved audit.
We also compute 97.5\% ES, vary the rounding step and examine
three twenty-year periods. This retrospective exercise makes no
forecast and requires no independence across months.

\subsubsection{What the pairwise reports establish}
The reports show 104 technology triggers, 84 energy triggers
and 36 joint triggers. In the nine months with $z=10$ each
contract paid six times. Both must have paid in three to six months.
Each additional joint payment replaces two \$15 losses by \$10
and \$20, raising the excess above \$15 by \$5 in this row.
To keep the total at 36, a joint payment can disappear from
a row where no loss exceeds \$15.

\begin{table}[!b]
\caption{Gross expected shortfall in dollars per \$100. The low and
high values use only the pair reports for that period and rounding
step. The linked value uses the dates. Changing the step changes the
baseline loss and its two pair reports. Entries are rounded to three
decimals.}
\label{tab:monthly}
\centering\small
\begin{tabular}{@{}lrr rrr rrr@{}}
\toprule
 & & & \multicolumn{3}{c}{Worst 5\%} & \multicolumn{3}{c}{Worst 2.5\%}\\
\cmidrule(lr){4-6}\cmidrule(l){7-9}
Years&Step&Months&Low&Linked&High&Low&Linked&High\\
\midrule
1965--2024&2.5&720&19.306&19.792&20.278&23.056&23.194&23.472\\
1965--1984&2.5&240&18.333&18.750&19.583&21.667&21.667&22.083\\
1985--2004&2.5&240&17.500&18.125&18.542&22.917&22.917&22.917\\
2005--2024&2.5&240&21.042&21.250&21.458&24.167&24.167&24.167\\
\midrule
1965--2024&1&720&19.500&19.972&20.167&23.167&23.167&23.167\\
1965--2024&5&720&19.722&20.000&20.417&23.333&23.333&23.333\\
\bottomrule
\end{tabular}
\end{table}

By \cref{thm:sweep}, 95\% ES ranges from $695/36$ to $365/18$.
Requiring whole months preserves the minimum and can lower the
maximum by at most $5/72$ (\cref{thm:integer}), less than its
excess of $5/18$ over the limit. In each row of \cref{tab:monthly}
we found whole-month allocations attaining both unrounded endpoints
at each confidence level.

Restoring the dates gives $475/24$, or $5/24$ below the limit.
The full-period 95\% interval straddles \$20 at all three rounding
steps. With the \$2.50 step the pair reports
alone settle each twenty-year audit. The first two periods pass
and the last fails.

\subsubsection{Joint bounds on 95\% and 97.5\% ES}

At the \$2.50 step, six of the 17 manufacturing loss levels admit
more than one joint count.
Write $w,u,v$ for the counts at \$5, \$7.50 and \$10.
The entries below count months.
\[
\begin{array}{c|rrrrrr}
 z&-2.5&0&2.5&5&7.5&10\\ \hline
 720m_i&161&144&113&58&24&9\\
 720x_i&2&7&24&30&20&6\\
 720y_i&5&10&22&15&14&6\\
 720\ell_i&0&0&0&0&10&3\\
 720u_i&2&7&22&15&14&6\\
 \text{Linked count}&0&2&1&6&11&4
\end{array}
\]
The last row uses the restored dates. The pair reports alone
fix its sum. The six displayed levels account for
72 of the 84 energy triggers. In the 13 months with $z>10$,
losses total \$320. Twelve have both triggers and lose more than
\$17.50. One has $z=12.5$ and a single trigger, losing exactly
\$17.50. These twelve joint triggers exhaust the remaining energy
triggers, leaving $36-12=24$ joint triggers at the six displayed
levels.

Write $H_{18},H_{36}$ for the means of the worst 18 and 36 losses.
For $H_{18}$, a cutoff is 17.5 since $12+v\le18$ months exceed
it and $13+u+v\ge18$ reach it. For $H_{36}$, $13+u+v\le36$
exceed 15 and at least $13+(34-u)+(12-v)\ge36$ reach 12.5.
These consecutive loss levels therefore include a cutoff.
Summing excess losses gives
\begin{align}
 18 H_{18}&=407.5+2.5v,\label{eq:eighteen}\\
 36 H_{36}&=665+5v+2.5u-2.5(11+v-u-w)_+ .\label{eq:thirtysix}
\end{align}
In \eqref{eq:eighteen} the 13 months contribute $320-13(17.5)$
above the cutoff, and each joint trigger at $z=10$ adds 2.5.
In \eqref{eq:thirtysix}, $13+(12-v)+u+w$ months reach 15.
Any shortfall from 36 must come from losses of 12.5.

For fixed $3\le v\le6$ the sharp bounds on $36H_{36}$ are
$687.5+2.5v$ and $700+5v$. The total increases weakly in $u,w$.
The minimum occurs at $u=10,w=0$. Increase $w$ to $1+v$, then
increase $u$ to 14 with $w=11+v-u$. The first three rows absorb
$24-u-v-w\in[0,31]$ throughout. Each unit step raises the total
by 2.5, giving $9+10+11+12=42$ feasible pairs for whole months
in \cref{fig:paired}. Fractional counts fill the trapezoid.

\input{paired}

\subsubsection{What the \$10 count identifies}

The upper total $700+5v$ is at most \$720 if and only if $v\le4$.
The custodian reports that both contracts paid in four of the
nine months with a \$10 baseline loss. This fixes 97.5\% ES at
$H_{18}=835/36$.
For 95\% ES it leaves $19.375\le H_{36}\le20$, enough to certify
compliance.
To check the upper certificate in \eqref{eq:price}, fix the \$10 row
at $4/720$. Above a strike of 15 the 13 months with $z>10$,
four joint payments at \$10 and at most 14 at \$7.50 contribute
\[
 720D_+(15,0)=36(15)+[320-13(15)]+4(5)+14(2.5)=720.
\]
Equality is attainable, so a strict limit or a constant \$0.10
monthly cost per \$100 would leave the verdict open.

If the pair reports are exact but the reply can err by at most one month,
$v$ can be 3, 4 or 5. The sharp bounds become $695/36$ and $725/36$.
A breach is possible at five. To certify compliance from this reply
alone, the officer must rule out an undercount.

For real-valued tables, the smallest worst-case width is $25/36$
at \$7.50, compared with $55/72$ at \$10 (\cref{prop:disclosure}).
Whole months give the same choice and widths.
The six counts admit 1,975 integer allocations with sum 24.
Grouping them by each count in turn and applying \eqref{eq:thirtysix}
gives worst widths of $14,14,13,11,10,11$ in units of $2.5/36$,
in the order of the six rows.
With only the observed count $u=11$, the bounds on $H_{36}$ are
$175/9$ and $1445/72$, on opposite sides of \$20. In
\eqref{eq:thirtysix} the extremes use $(v,w)=(3,0)$ and
$(6,6)$, respectively.

\subsubsection{A stopping rule for exact counts}\label{sec:staged}
The officer can settle the audit with at most three requests.
By \eqref{eq:thirtysix}, the worst 36 losses,
in units of \$2.50, total
\[
 \frac{36H_{36}}{2.5}=\min\{266+2v+u,\ 255+v+2u+w\}.
\]
The limit in these units is 288. A breach occurs exactly when
$2v+u>22$ and $v+2u+w>33$.

Start with $v$ at \$10. If $v\le4$, certify compliance since $u\le14$.
Otherwise request $u$ at \$7.50. If $2v+u\le22$, certify compliance.
If $2v+u>22$ and $v+2u>33$, report a breach since $w\ge0$.
In the remaining case request $w$ at \$5 and report a breach
exactly when $w>33-v-2u$. A third count is necessary at this
stage. The row bounds permit both $w=0$ and $w=24-v-u$.
The former passes and the latter gives $v+2u+w=24+u>33$.

Even an adaptive choice of rows can require three answers.
Consider the feasible joint counts $(0,0,3,3,13,5)$. They give
$36H_{36}=722.5$, a breach. Any two requests leave at least one of
$w,u,v$ undisclosed and at least one of the first three rows
unqueried. Reduce an undisclosed count among $w,u,v$ by one and
raise the count in an unqueried earlier row by one. Update the
other cells by \eqref{eq:row}. Every transfer respects the row bounds and
preserves both answers. The new total is 720 if $w$ changed and
717.5 otherwise, so the book passes. Thus three individual row
counts are necessary in the worst case, even for indivisible months.

%% file: paired.tex
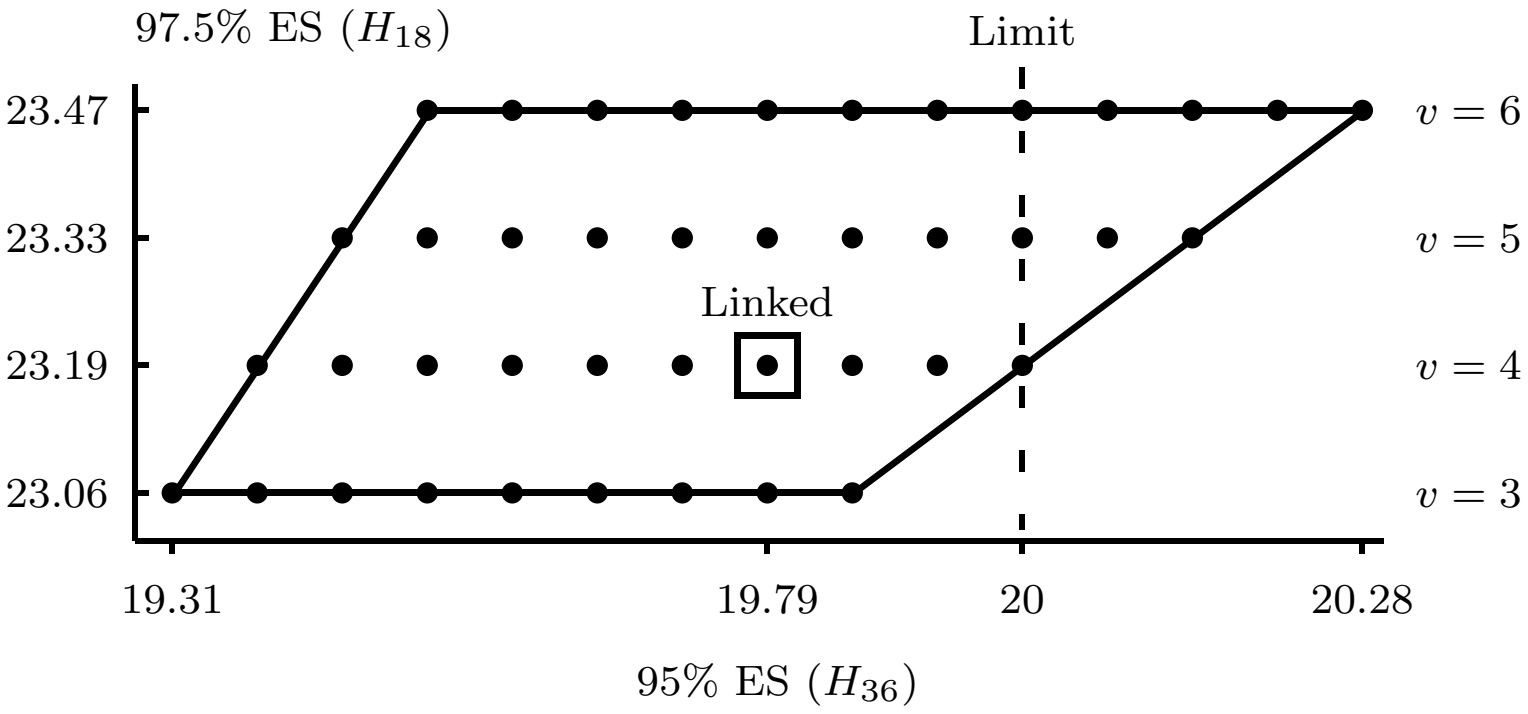
\begin{figure}[tbp]
\centering
\setlength{\unitlength}{1pt}
\begin{picture}(330,138)
\footnotesize
\linethickness{1.1pt}
\put(47,31){\line(1,0){235}}
\put(47,31){\line(0,1){86}}
\multiput(47,40)(0,24){4}{\line(1,0){2.5}}
\put(54,31){\line(0,-1){2.5}}
\put(166,31){\line(0,-1){2.5}}
\put(214,31){\line(0,-1){2.5}}
\put(278,31){\line(0,-1){2.5}}
\put(47,127){\makebox(0,0)[l]{97.5\% ES ($H_{18}$)}}
\put(168,4){\makebox(0,0){95\% ES ($H_{36}$)}}
\put(214,127){\makebox(0,0){Limit}}
\put(42,40){\makebox(0,0)[r]{$23.06$}}
\put(42,64){\makebox(0,0)[r]{$23.19$}}
\put(42,88){\makebox(0,0)[r]{$23.33$}}
\put(42,112){\makebox(0,0)[r]{$23.47$}}
\put(54,20){\makebox(0,0){$19.31$}}
\put(166,20){\makebox(0,0){$19.79$}}
\put(214,20){\makebox(0,0){$20$}}
\put(278,20){\makebox(0,0){$20.28$}}
\put(214,33){\line(0,1){3}}
\multiput(214,44)(0,12){7}{\line(0,1){4}}
\linethickness{1.25pt}
\put(54,40){\line(1,0){128}}
\put(54,40){\rotatebox[origin=l]{56.30993}{\line(1,0){86.53323}}}
\put(102,112){\line(1,0){176}}
\put(182,40){\rotatebox[origin=l]{36.86990}{\line(1,0){120}}}
\multiput(54,40)(16,0){9}{\circle*{4}}
\multiput(70,64)(16,0){10}{\circle*{4}}
\multiput(86,88)(16,0){11}{\circle*{4}}
\multiput(102,112)(16,0){12}{\circle*{4}}
\put(161,59){\framebox(10,10){}}
\put(166,76){\makebox(0,0){Linked}}
\put(288,40){\makebox(0,0)[l]{$v=3$}}
\put(288,64){\makebox(0,0)[l]{$v=4$}}
\put(288,88){\makebox(0,0)[l]{$v=5$}}
\put(288,112){\makebox(0,0)[l]{$v=6$}}
\end{picture}
\caption{Gross ES in dollars per \$100, 1965--2024. The 42 dots show all
attainable pairs for whole months, grouped by the count $v$ of joint
payments in the nine months with a \$10 baseline loss. Fractional counts
fill the trapezoid. The square marks the linked history. At $v=4$,
$H_{36}$ reaches but never exceeds the \$20 limit (dashed line).
Axis labels are rounded.}
\label{fig:paired}
\end{figure}

%% file: verification.tex
\pagebreak[3]
\section{Conclusions}\label{sec:implications}

Even when the three pairwise reports admit a common joint law,
the risk officer must check that they cover the same records,
weights, and payoffs.

If the officer can choose one row in advance, the \$7.50 row
minimizes the worst absolute error of the midpoint estimate in
the historical audit. Taken separately, the observed counts of
11 joint payments at \$7.50
and four at \$10 each leave a 95\% ES interval of width \$0.625
per \$100 of notional. The first interval straddles \$20. The
second ends at \$20, so only the second reply certifies compliance
with the inclusive limit.

The officer can use \eqref{eq:verdict} before requesting any counts
to test whether a fixed list guarantees a decision. In this audit,
three exact row counts are necessary and sufficient in the worst case,
even if the officer chooses each row after seeing the previous replies.

\paragraph{Disclosure on AI Use.}
Throughout this project, we worked extensively with OpenAI's
ChatGPT and Codex to review the literature, develop theorems and proofs,
formalize selected results in Lean, run simulations, and prepare the text,
tables, and figures. We have checked all AI-generated arguments, and we
take full responsibility for the contents of this paper.